\documentclass[10pt,oneside]{amsart}
\usepackage{amsmath, amssymb, amsthm, geometry}
\usepackage{hyperref}

\newtheorem{theorem}{Theorem}[section]
\newtheorem{lemma}{Lemma}[section]
\newtheorem{corollary}{Corollary}[section]
\newtheorem{definition}{Definition}[section]
\newtheorem{remark}{Remark}[section]

\title[A Counterexample to the Mi\~na-D\'{\i}az--Rubin Problem]{A Counterexample to the Mi\~na-D\'{\i}az--Rubin Problem on Equipotential Chebyshev Polynomials}

\author{Yingqing Xiao}
\address{Yingqing Xiao, School of Mathematics, Hunan University, Changsha 410082, P.R. China}
\email{ouxyq@hnu.edu.cn}

\author{Yali Zheng}
\address{Yali Zheng, School of Mathematics, Hunan University, Changsha 410082, P.R. China}
\email{zheng92542021@163.com}

\makeatletter
\@ifundefined{subjclassname@2020}{\@namedef{subjclassname@2020}{\textup{2020} Mathematics Subject Classification}}{}
\makeatother

\begin{document}

\begin{abstract}
We show that the monic Faber polynomial $F_{d^k}$ associated with a monic centered polynomial $P$ of degree $d\ge 2$ coincides with the iterate $P^k$. Using this observation together with the results of Xiao--Qiu on Chebyshev polynomials on Julia sets and equipotential curves, we reformulate a problem of Mi\~na-D\'{\i}az--Rubin in terms of geometric centers. We construct a quintic polynomial whose connected Julia set has geometric center at the origin, whereas the geometric center of every equipotential curve lies on the negative real axis. This gives a negative answer to the problem.
\end{abstract}

\maketitle

\section{Introduction}

Chebyshev polynomials on compact subsets of the complex plane are central objects in approximation theory and potential theory. For a compact set $K\subset\mathbb{C}$ with infinitely many points, the monic Chebyshev polynomial $T_{n,K}$ of degree $n$ is the unique monic polynomial that minimizes the supremum norm on $K$ among all monic polynomials of degree $n$~\cite{MD-R}. The study of these extremal polynomials dates back to the work of P.~L.~Chebyshev on the interval $[-1,1]$ and was later extended to general compact sets by G.~Faber~\cite{Faber}. For general accounts of Chebyshev polynomials, see~\cite{Achieser,NSZ}.
Let $\Omega$ denote the unbounded connected component of $\widehat{\mathbb{C}}\setminus K$. By the maximum modulus principle, we have $T_{n,K}=T_{n,\partial\Omega}$. Consequently, the Chebyshev polynomials associated with a compact set coincide with those of its outer boundary; without loss of generality, one may assume $\Omega=\widehat{\mathbb{C}}\setminus K$. Provided that $K$ possesses positive logarithmic capacity $\operatorname{cap}(K)>0$, the domain $\Omega$ admits a Green function $g_\Omega(z,\infty)$ with a pole at infinity. For a comprehensive treatment of Green functions, logarithmic capacity, and related concepts in potential theory, we refer the reader to~\cite{Garnett-Marshall,Ransford}.

In this work, we focus on the Chebyshev polynomials associated with the level curves of the Green function, defined by
\[
L_r:=\{z\in\Omega\setminus\{\infty\}:g_\Omega(z,\infty)=\log r\},\qquad r>1,
\]
which are commonly referred to as equipotential curves. Near infinity there exists a meromorphic function $\Phi$ with a simple pole at infinity and $\Phi(z)/z\to 1/\operatorname{cap}(K)$ such that (see, e.g.,~\cite[Sec.~3]{Widom})
\begin{equation}\label{eq:green-phi}
g_\Omega(z,\infty)=\log|\Phi(z)|,\qquad |z|\text{ sufficiently large}.
\end{equation}
If $\Omega$ is simply connected, $\Phi$ extends to the normalized conformal map of $\Omega$ onto the exterior of the closed unit disk, including infinity. In general, only its expansion at infinity is needed. We write $F_n$ for the polynomial part of $(\operatorname{cap}(K)\Phi(z))^n$, so that $F_n$ is monic.

For special compact sets such as intervals, lemniscates, and polynomial Julia sets, explicit representations of Chebyshev polynomials have been obtained. Faber~\cite{Faber} established foundational results for polynomial lemniscates. Stawiska~\cite{Stawiska} derived explicit Chebyshev polynomials for quadratic Julia sets. Xiao--Qiu~\cite{XQ1,XQ2} generalized these results to arbitrary monic polynomials, giving explicit formulas for Chebyshev polynomials of degrees $d^k$ ($d$ being the degree of the polynomial) on Julia sets and their equipotential curves.

In a recent paper, Mi\~na-D\'{\i}az--Rubin~\cite{MD-R} proved that the $n$-th Chebyshev polynomial on an equipotential curve $L_r$ converges to the monic Faber polynomial $F_n$ as $r\to\infty$. They posed the following problem:

\begin{quote}
\textbf{Mi\~na-D\'{\i}az--Rubin Problem.} Let $K\subset\mathbb{C}$ be a compact set with positive logarithmic capacity. If for some $n\in\mathbb{N}$, the Chebyshev polynomial $T_{n,K}$ coincides with the monic Faber polynomial $F_n$ induced by the Green function of $K$, does it follow that $T_{n,L_r}=F_n$ for every equipotential curve $L_r$ of $K$?
\end{quote}
In this paper, we investigate this open problem in the context of polynomial Julia sets. We first observe that $F_{d^k}(z)=P^k(z)$ for any monic centered polynomial $P$ of degree $d\ge 2$, where centered means that the coefficient of $z^{d-1}$ is zero. This follows directly from the B\"ottcher functional equation and the definition of Faber polynomials.
Using the results of Xiao--Qiu~\cite{XQ2}, we then reformulate the open problem for polynomial Julia sets as a question about the invariance of geometric centers: given a monic centered polynomial $P$ whose Julia set $J_P$ has geometric center at the origin, does every equipotential curve $\Gamma_P(R)$ also have geometric center at the origin? We show that this reformulation is exact for degrees of the form $n=d^k$.
Finally, we construct an explicit monic centered quintic $P$ for which $J_P$ is connected and has geometric center at the origin, but the geometric centers of $\Gamma_P(R)$ are strictly negative for every $R>1$. Thus the hypothesis of the problem holds for $n=5^k$, $k\ge 1$, while the conclusion fails.

\section{Preliminaries}

Throughout this paper, $\mathbb{C}$ denotes the complex plane, and $\widehat{\mathbb{C}}=\mathbb{C}\cup\{\infty\}$ denotes the Riemann sphere. For a compact set $K\subset\mathbb{C}$, we denote by $\|f\|_K=\max_{z\in K}|f(z)|$ the supremum norm of a continuous function $f$ on $K$.

\begin{definition}[Chebyshev Polynomial]
Let $K\subset\mathbb{C}$ be a compact set with infinitely many points. For each integer $n\ge 1$, there exists a unique monic polynomial $T_{n,K}$ of degree $n$ that minimizes the supremum norm over $K$:
\[
\|T_{n,K}\|_K=\inf\left\{\max_{z\in K}|z^n+a_1z^{n-1}+\cdots+a_n|:a_1,\ldots,a_n\in\mathbb{C}\right\}.
\]
The polynomial $T_{n,K}$ is called the $n$-th monic Chebyshev polynomial associated with $K$.
\end{definition}

\begin{definition}[Geometric Center]
Let $K\subset\mathbb{C}$ be a nonempty compact set. The geometric center of $K$ is the center of the smallest closed disk containing $K$. We denote the geometric center of $K$ by $c(K)$.
\end{definition}

The following observation will be used for both the Julia set and its equipotential curves. Write $\overline{D}(x,r)=\{z\in\mathbb C:|z-x|\leq r\}$.

\begin{lemma}\label{lem:diameter}
Let $K\subset\mathbb C$ be compact and let $x,y\in K$. Put $z=(x+y)/2$ and $r=|x-y|/2$. If $K\subset\overline{D}(z,r)$, then $\overline{D}(z,r)$ is the unique smallest closed disk containing $K$. In particular, $c(K)=z$.
\end{lemma}
\begin{proof}
Let $\overline{D}(c,R)$ be any closed disk containing $K$. Since it contains both $x$ and $y$, the parallelogram identity gives
\[
 R^2\geq\frac{|x-c|^2+|y-c|^2}{2}=r^2+|z-c|^2.
\]
Thus $R\geq r$, with equality only if $c=z$. Since $\overline{D}(z,r)$ contains $K$ by assumption, the result follows.
\end{proof}

\subsection{Basic notions from complex dynamics}

Throughout this section, let $P$ be a monic polynomial of degree $d\ge 2$ on the complex sphere $\widehat{\mathbb{C}}$. We denote by $P^n(z)$ the $n$-th iterate of $P$, defined recursively by
\[
P^n(z)=P(P^{n-1}(z)),\quad n\in\mathbb{N},\quad P^0(z)=z.
\]
The Julia set $J_P$ of $P$ is defined as the set of points where the family of iterates $\{P^n(z)\}_{n\ge 0}$ fails to be normal. Its complement is the Fatou set, and each connected component of the Fatou set is called a Fatou component. For the standard theory, we refer the reader to~\cite{Beardon,Milnor}.

The Julia set is a completely invariant compact subset, meaning that
\[
P(J_P)=J_P=P^{-1}(J_P).
\]

Define
\[
K_P=\{z\in\widehat{\mathbb{C}}:P^n(z)\not\to\infty\}\quad\text{and}\quad A_P(\infty)=\widehat{\mathbb{C}}\setminus K_P=\{z\in\widehat{\mathbb{C}}:P^n(z)\to\infty\}.
\]
The set $K_P$ is called the filled Julia set of $P$, and $A_P(\infty)$ is the Fatou component of $P$ containing infinity. Both are completely invariant under $P$, and their common boundary is the Julia set $J_P$.

By B\"ottcher's theorem~\cite[Sec.~9]{Milnor}, there exists a conformal mapping $\Phi$, defined on a neighbourhood $U$ of $\infty$, which is given by the limit
\[
\Phi(z)=\lim_{n\to\infty}(P^n(z))^{1/d^n},\qquad z\in U,
\]
where the branches are chosen to be asymptotic to $z$ at infinity. It satisfies the normalisation conditions
\[
\Phi(\infty)=\infty,\qquad \lim_{z\to\infty}\frac{\Phi(z)}{z}=1,
\]
together with the functional equation
\[
\Phi(P(z))=\Phi(z)^d,\qquad z\in U.
\]
Furthermore, by shrinking $U$ if necessary, $\Phi$ admits the Laurent expansion
\[
\Phi(z)=z+a_0+\frac{a_1}{z}+\frac{a_2}{z^2}+\cdots,\qquad z\in U.
\]
When the Julia set $J_P$ is connected, the B\"ottcher map extends conformally to the whole domain $\widehat{\mathbb{C}}\setminus K_P$, yielding a conformal isomorphism
\[
\Phi:\widehat{\mathbb{C}}\setminus K_P\longrightarrow\widehat{\mathbb{C}}\setminus\overline{\Delta},
\]
where $\Delta$ denotes the open unit disk.

We now introduce the Green function $G:\mathbb{C}\to\mathbb{R}^+\cup\{0\}$ of the filled Julia set, defined by
\[
G(z)=\lim_{n\to\infty}\frac{1}{d^n}\log^+|P^n(z)|,
\]
with the notation $\log^+|z|=\max\{0,\log|z|\}$.

The function $G$ is harmonic on $\mathbb{C}\setminus K_P$ and vanishes precisely on $K_P$; indeed, it is the Green function of the domain $\widehat{\mathbb{C}}\setminus K_P$ with pole at infinity. Consequently, for each $R>1$, the equipotential curve of level $R$ is given by
\[
\Gamma_P(R)=\{z\in\mathbb{C}\setminus K_P:G(z)=\log R\}.
\]
Near infinity we have $G(z)=\log|\Phi(z)|$, and hence $\operatorname{cap}(J_P)=1$. When $J_P$ is connected, this identity holds throughout $\mathbb{C}\setminus K_P$.

Finally, the following invariance properties hold:
\[
P(\Gamma_P(R))=\Gamma_P(R^d)\quad\text{and}\quad \Gamma_P(R)=P^{-1}(\Gamma_P(R^d)).
\]

\begin{definition}[Faber Polynomial]
Let $\Phi$ be the B\"ottcher map of a monic polynomial $P$ of degree $d\ge 2$. For each integer $m\ge 0$, the Laurent expansion of $\Phi(z)^m$ at infinity has the form
\[
\Phi(z)^m=F_m(z)+O(1/z),
\]
where $F_m$ is the Faber polynomial of degree $m$ associated with $J_P$. It is already monic since $\Phi(z)/z\to1$ as $z\to\infty$.
\end{definition}

We shall use the following results of Xiao--Qiu~\cite{XQ2}. For the Julia set case, see also Kamo--Borodin~\cite{KB}.

\begin{theorem}[\cite{XQ2}]\label{thm:XQ}
Let $P$ be a monic polynomial of degree $d\ge 2$, and let $J_P$ be its Julia set. Let $\Gamma_P(R)$ be the equipotential curve of level $R>1$. Then for every $k\ge 1$,
\[
T_{d^k,J_P}(z)=P^k(z)-c_P~
\mathrm{and}~
T_{d^k,\Gamma_P(R)}(z)=P^k(z)-c_{R,k},
\]
where $c_P$ is the geometric center of $J_P$, and $c_{R,k}$ is the geometric center of the equipotential curve $\Gamma_P(R^{d^k})$.
\end{theorem}

\section{Faber Polynomials and Reformulation of the Open Problem}

Theorem~\ref{thm:XQ} shows that, in degree $d^k$, the Chebyshev polynomials on $J_P$ and on its equipotential curves differ from the iterate $P^k$ only by constants. We first use the B\"ottcher functional equation to show that, when $P$ is centered, the corresponding Faber polynomial is precisely $P^k$. In this case, the question of Mi\~na-D\'{\i}az--Rubin takes a simple geometric form: if the smallest disk containing $J_P$ is centered at the origin, must the same be true of the smallest disk containing each equipotential curve?

We answer this question in the negative by constructing a quintic polynomial with two fixed points at opposite ends of a diameter of the smallest disk containing its Julia set. The key step is to show that the center of every equipotential curve lies strictly to the left of the origin. We first study the two real points of each equipotential curve. We then show that any point outside the disk with these two points as endpoints of a diameter would move progressively farther outside the corresponding disks under iteration.

\subsection{Faber polynomials of degrees \texorpdfstring{$d^k$}{d to the power k}}

Let $P(z)=z^d+p_{d-1}z^{d-1}+\cdots$. Comparing the coefficients of $z^{d-1}$ in $\Phi(P(z))=\Phi(z)^d$ gives $a_0=p_{d-1}/d$. Thus $\Phi(z)=z+O(1/z)$ precisely when $P$ is centered. We record the following consequence.

\begin{theorem}\label{thm:BF}
Let $P$ be a monic centered polynomial of degree $d\ge 2$. For every integer $k\ge 1$,
\[
F_{d^k}(z)=P^k(z).
\]
\end{theorem}

\begin{proof}
Let $\Phi$ be the B\"ottcher map of $P$, so that $\Phi(z)=z+O(1/z)$ at infinity. By the B\"ottcher functional equation,
\[
\Phi(P(z))=\Phi(z)^d.
\]
Iterating this identity $k$ times, we obtain
\begin{equation}\label{eq:BF1}
\Phi(P^k(z))=\Phi(z)^{d^k}.
\end{equation}
Since $P^k$ is a monic polynomial of degree $d^k$, we have $P^k(z)\to\infty$ as $z\to\infty$. Using the asymptotic expansion $\Phi(w)=w+O(1/w)$, we get
\begin{equation}\label{eq:BF2}
\Phi(P^k(z))=P^k(z)+O\left(\frac{1}{P^k(z)}\right)=P^k(z)+O\left(z^{-d^k}\right).
\end{equation}
Combining~\eqref{eq:BF1} and~\eqref{eq:BF2}, we obtain
\begin{equation}\label{eq:BF3}
\Phi(z)^{d^k}=P^k(z)+O(z^{-d^k}).
\end{equation}
By the definition of Faber polynomials, the Laurent expansion of $\Phi(z)^{d^k}$ at infinity has the form
\[
\Phi(z)^{d^k}=F_{d^k}(z)+O(1/z).
\]
Therefore,
\[
F_{d^k}(z)-P^k(z)=O(1/z),\qquad z\to\infty.
\]
The left-hand side is a polynomial. A non-zero polynomial cannot tend to $0$ at infinity; hence it must be identically zero. Thus
\[
F_{d^k}(z)=P^k(z)
\]
for every $k\ge 1$. This completes the proof.
\end{proof}

\begin{remark}
For a general monic polynomial the same argument gives $F_{d^k}=P^k+p_{d-1}/d$. In particular, if $Q(z)=P(z+\alpha)-\alpha$, then $J_Q=J_P-\alpha$ and the coefficient of $z^{d-1}$ in $Q$ is $p_{d-1}+d\alpha$. By Theorem~\ref{thm:XQ}, equality of the Chebyshev and monic Faber polynomials on the Julia set in degree $d^k$ is therefore invariant under translation.
\end{remark}

\subsection{Reformulation for Polynomial Julia Sets}

Let $P$ be a monic centered polynomial of degree $d\ge 2$ with connected Julia set $J_P$. Let $K=J_P$ and let $L_r=\Gamma_P(r)$ be the equipotential curve of level $r>1$. The Green function of $K$ is $G_P(z)=\log|\Phi(z)|$, where $\Phi$ is the B\"ottcher map of $P$. The monic Faber polynomial $F_n$ is defined using the Laurent expansion of $\Phi(z)^n$.

By Theorem~\ref{thm:BF}, for $n=d^k$ we have
\[
F_{d^k}(z)=P^k(z).
\]
By Theorem~\ref{thm:XQ},
\[
T_{d^k,J_P}(z)=P^k(z)-c_P,
\]
and
\[
T_{d^k,\Gamma_P(r)}(z)=P^k(z)-c_{r,k},
\]
where $c_P$ is the geometric center of $J_P$, and $c_{r,k}$ is the geometric center of $\Gamma_P(r^{d^k})$.

Therefore, for $n=d^k$, the hypothesis of the open problem becomes
\[
T_{d^k,J_P}(z)=F_{d^k}(z)
\]
which is equivalent to
\[
P^k(z)-c_P=P^k(z),
\]
i.e.,
\[
c_P=0.
\]
The desired conclusion
\[
T_{d^k,\Gamma_P(r)}(z)=F_{d^k}(z)
\]
is equivalent to
\[
P^k(z)-c_{r,k}=P^k(z),
\]
i.e.,
\[
c_{r,k}=0.
\]

We have thus established the following reformulation.

\begin{corollary}\label{cor:reform}
For monic centered polynomials $P$ of degree $d\ge 2$ with connected Julia sets, the Mi\~na-D\'{\i}az--Rubin open problem for degrees of the form $n=d^k$ is equivalent to the following geometric statement:

If the geometric center of the Julia set $J_P$ is the origin, then for every $r>1$ and every $k\ge 1$, the geometric center of the equipotential curve $\Gamma_P(r^{d^k})$ is also the origin.
\end{corollary}

\subsection{A counterexample}

Xiao--Qiu~\cite{XQ2} provided an explicit example showing that, in general, the Chebyshev polynomials on a Julia set and on its equipotential curves need not coincide. Their example is the cubic polynomial $P(z)=z^3-7z+3$. They proved that the geometric center $c_P$ of $J_P$ is nonzero, while the geometric centers of its equipotential curves tend to zero as $R\to\infty$. Consequently,
\[
 T_{3^k,J_P}(z)=P^k(z)-c_P\ne P^k(z)=F_{3^k}(z).
\]
Thus the hypothesis of the Mi\~na-D\'{\i}az--Rubin problem is not satisfied. 

To obtain a counterexample, we keep two opposite points of the smallest disk containing the Julia set fixed while breaking the symmetry of the polynomial. Put
\[
 a=\frac1{10},\qquad b=\frac1{1000},\qquad s=(1+a)^{1/4},
\]
and consider the monic centered polynomial
\begin{equation}\label{eq:quintic}
 P(z)=z^5-\frac{a}{s^2}z^3+\frac{b}{s}z^2-bs.
\end{equation}
Under the change of variables $z=s\zeta$, this polynomial becomes
\[
 f(\zeta)=s^{-1}P(s\zeta)=(1+a)\zeta^5-a\zeta^3+b(\zeta^2-1).
\]
In particular, the last term vanishes at both fixed points $\pm1$ of the odd part of $f$.

\begin{lemma}\label{lem:disk}
The Julia set $J_P$ is connected and has geometric center at the origin.
\end{lemma}
\begin{proof}
On $|\zeta|=1/2$, we have
\[
 |-3a\zeta^2+2b\zeta|\leq \frac{3}{4}a+b<\frac{5}{16}(1+a).
\]
Thus on $|\zeta|=1/2$,
\begin{align*}
|f'(\zeta)-5(1+a)\zeta^4|=|-3a\zeta^2+2b\zeta|<\frac{5}{16}(1+a)=|5(1+a)\zeta^4|.
\end{align*}
By Rouch\'e's theorem, all four zeros of $f'(\zeta)=5(1+a)\zeta^4-3a\zeta^2+2b\zeta$ lie in $|\zeta|<1/2$. Since
\[
 |f(\zeta)|\leq (1+a)/32+a/8+5b/4<1/2~\text{when $|\zeta|\leq1/2$},
\]
all critical orbits are bounded. Hence $J_f$ is connected~\cite{Milnor}.

For $\zeta=e^{it}$,
\begin{align*}
 |f(\zeta)|^2-1
 &=4\{a(1+a)+b^2\}\sin^2t\\
 &\quad+4b\sin t\{(1+a)\sin 4t-a\sin 2t\}\\
 &\geq4\{a(1+a)+b^2-b(4+6a)\}\sin^2t\geq0,
\end{align*}
where we used $|\sin kt|\leq k|\sin t|$ for positive integers $k$. Since $a+2b<1+a$, on $|z|=1$
\begin{align*}
|f(\zeta)-(1+a)\zeta^5|=|-a\zeta^3+b(\zeta^2-1)|\leq a+2b<1+a=|(1+a)\zeta^5|.
\end{align*}
Rouch\'e's theorem shows that all five zeros of $f$ lie in the open unit disk. Thus $\zeta/f(\zeta)$ is holomorphic on the exterior of the closed unit disk, vanishes at infinity and has modulus at most one on the unit circle. The maximum modulus principle gives $|f(\zeta)|>|\zeta|$ for $|\zeta|>1$, which implies that every such orbit escapes to infinity.

It follows that $K_f$ lies in the closed unit disk. Since $f(\pm1)=\pm1$, both points belong to $\partial K_f=J_f$. Thus $J_P=sJ_f$ is connected, lies in $|z|\leq s$ and contains $\pm s$. By Lemma~\ref{lem:diameter} with $x=-s$ and $y=s$, the smallest closed disk containing $J_P$ is $\overline{D}(0,s)$. Hence $c(J_P)=0$.

\end{proof}

\begin{theorem}\label{thm:counter}
For the polynomial $P$ in~\eqref{eq:quintic}, the geometric center of the equipotential curve $\Gamma_P(R)$ satisfies
\[
 c(\Gamma_P(R))=-\frac{b}{5s}R^{-2}+O(R^{-4})~\text{as $R\to\infty$}.
\]
Moreover, for every $R>1$, writing $\Psi=\Phi^{-1}$, we have
\[
 c(\Gamma_P(R))=\frac{\Psi(R)+\Psi(-R)}2<0.
\]
\end{theorem}
\begin{proof}
Let $\Psi=\Phi^{-1}$. Since $P$ has real coefficients and $\Phi$ has the standard normalization at infinity,
\[
\Psi(\overline w)=\overline{\Psi(w)}.
\]
Comparing coefficients in $P(\Psi(w))=\Psi(w^5)$ gives the Laurent expansion
\[
\Psi(w)=w+Aw^{-1}+Bw^{-2}+O(w^{-3}),\qquad
A=\frac{a}{5s^2}>0,\quad B=-\frac{b}{5s}<0.
\]
For $R>1$, set
\[
h_R=\frac{\Psi(R)+\Psi(-R)}2,
\qquad
r_R=\frac{|\Psi(R)-\Psi(-R)|}{2}.
\]
The odd powers in the Laurent expansion cancel in the average, so
\[
h_R=BR^{-2}+O(R^{-4}).\tag{3.1}
\]
We first prove that, for all sufficiently large $R$, the smallest disk containing $\Gamma_P(R)$ is the disk with center $h_R$ and radius $r_R$. We then prove the disk containment at every level directly, using a growth estimate for points outside the candidate disk.

{\bf Step 1: the enclosing disk at high levels.}
The parametrization of the equipotential curve is
\[
z(t)=\Psi(Re^{it}),\qquad 0\leq t\leq2\pi.
\]
Define the squared distance from this point to $h_R$ by
\[
D_R(t)=|\Psi(Re^{it})-h_R|^2.
\]
In particular, $D_R(0)=D_R(\pi)=r_R^2$.

To estimate $D_R(t)$, write one more term of the Laurent expansion as
\[
\Psi(w)=w+Aw^{-1}+Bw^{-2}+Cw^{-3}+O(w^{-4}).
\]
The Laurent series and its first two angular derivatives have uniform remainder estimates on $|w|=R$ as $R\to\infty$. Substituting $w=Re^{it}$ and using (3.1), we obtain
\[
\Psi(Re^{it})-h_R
=Re^{it}+AR^{-1}e^{-it}
 +BR^{-2}(e^{-2it}-1)+CR^{-3}e^{-3it}+O(R^{-4}).
\]
On squaring the modulus, the leading nonconstant term comes from the product of $Re^{it}$ and $AR^{-1}e^{-it}$. Thus
\[
D_R(t)=R^2+2A\cos(2t)+E_R(t),
\qquad \|E_R\|_{C^2[0,2\pi]}=O(R^{-1}).\tag{3.2}
\]
For clarity, the first error term is $2BR^{-1}(\cos 3t-\cos t)$; all remaining terms, together with their first two derivatives, are $O(R^{-2})$. This gives the stated $C^2$ bound.

We now show that $D_R(t)\leq D_R(0)$ for every $t$. The conjugation symmetry of $\Psi$ implies that $D_R'(0)=D_R'(\pi)=0$. Since $D_R(0)=D_R(\pi)$ and the term $R^2+2A\cos(2t)$ has equal values at $0$ and $\pi$, (3.2) also gives $E_R(0)=E_R(\pi)$. For $0\leq t\leq\pi$, let $\delta=\min\{t,\pi-t\}$ and choose the nearer endpoint $t_0\in\{0,\pi\}$. Taylor's theorem applied to $E_R$ at $t_0$ yields
\[
E_R(t)-E_R(0)\leq \frac12\|E_R''\|_\infty\delta^2,
\]
because $E_R(t_0)=E_R(0)$ and $E_R'(t_0)=0$. Therefore, by (3.2),
\[
D_R(t)-D_R(0)
\leq -4A\sin^2t+\frac12\|E_R''\|_\infty\delta^2.
\]
The elementary estimate $\sin t\geq 2\delta/\pi$ on $[0,\pi]$ now gives
\[
D_R(t)-D_R(0)
\leq \left(-\frac{16A}{\pi^2}+\frac12\|E_R''\|_\infty\right)\delta^2.
\]
Since $A>0$ is fixed and $\|E_R''\|_\infty=O(R^{-1})$, the coefficient is negative for sufficiently large $R$. Hence $D_R(t)<D_R(0)=r_R^2$ for $0<t<\pi$. Conjugation symmetry gives the same conclusion for $\pi<t<2\pi$. Consequently, $\Gamma_P(R)\subset\overline{D}(h_R,r_R)$. Since $\Psi(-R)$ and $\Psi(R)$ belong to the curve, Lemma~\ref{lem:diameter} gives $c(\Gamma_P(R))=h_R$. By (3.1) and $B<0$, this center is negative for all sufficiently large $R$.

{\bf Step 2: direct control at every level $R>1$.}
We work in the scaled coordinate $\zeta=z/s$, where the polynomial is
\[
f(\zeta)=(1+a)\zeta^5-a\zeta^3+b(\zeta^2-1).
\]
For the two real points on the level-$R$ curve, put
\[
u=\frac{\Psi(R)}s,\qquad v=\frac{\Psi(-R)}s,
\qquad m=\frac{u+v}{2},\qquad \rho=\frac{u-v}{2}.
\]
The real points $\Psi(R)$ and $\Psi(-R)$ vary continuously with $R>1$ and are asymptotic to $R$ and $-R$, respectively, as $R\to\infty$. Neither can cross $\pm s$, since $\pm s\in J_P$ whereas $\Psi(\pm R)\notin K_P$. Thus $u>1$, $v<-1$, and $\rho>1$. Also $|m|<\rho$. Define $m'$ and $\rho'$ in the same way at level $R^5$. The functional equation for $\Psi$ gives
\[
f(m+\rho)=m'+\rho',\qquad f(m-\rho)=m'-\rho'.\tag{3.3}
\]
Set $\epsilon=1/4000$. Taking the average of the two identities in (3.3) and expanding $f$ gives
\[
m'=mH+b(\rho^2-1),
\]
where
\[
H=5.5\rho^4-0.3\rho^2+(11\rho^2-0.1)m^2+1.1m^4+bm.
\]
Since $|m|<\rho$ and $\rho>1$, we have
\[
 H\geq 5.5\rho^4-0.3\rho^2-b\rho\geq (5.2-b)\rho^4>5\rho^4.
\]

We first show that the midpoint lies to the left of the origin. Since $m(R)=h_R/s$, (3.1) gives $m(R)<0$ for all sufficiently large $R$. If $m(R)\geq0$ for some $R>1$, then $m(R^5)=m(R)H+b(\rho(R)^2-1)>0$. Repeating this argument gives $m(R^{5^j})>0$ for every $j\geq1$, a contradiction since $R^{5^j}\to\infty$.

Suppose next that $|m(R)|\rho(R)^2\geq\epsilon$ for some $R>1$. Since $m(R)<0$ and $H\geq5\rho^4$, we have $m(R)H\leq-5\epsilon\rho(R)^2$. Therefore, using $b=4\epsilon$,
\[
m(R^5)\leq-5\epsilon\rho(R)^2+4\epsilon(\rho(R)^2-1)
=-\epsilon\rho(R)^2-4\epsilon\leq-5\epsilon.
\]
Consequently, $|m(R^5)|\rho(R^5)^2>\epsilon$, since $\rho(R^5)>1$. Repeating the same estimate shows that $m(R^{5^j})\leq-5\epsilon$ for every $j\geq1$. This contradicts $m(R^{5^j})\to0$ as $j\to\infty$. Hence
\[
-\frac{\epsilon}{\rho^2}<m<0
\qquad\text{for every }R>1.
\tag{3.4}
\]
In particular, $|m'|<\epsilon$. To prove the disk inclusion, fix any $R>1$ and measure distances from the midpoint in units of the half-diameter:
\[
 L_R(\zeta)=\frac{|\zeta-m(R)|}{\rho(R)}.
\]
We shall prove that
\[
 L_R(\zeta)>1\quad\Longrightarrow\quad
 L_{R^5}(f(\zeta))\geq L_R(\zeta)^5.
\tag{3.5}
\]
Thus a point outside the proposed disk would move farther away in these units at each iteration. To prove (3.5), put $w=(\zeta-m)/\rho$ and introduce the polynomials
\[
q(w)=\rho^{-3}\bigl(f(m+\rho w)-m'\bigr),
\qquad p(w)=1.1\rho^2w^5-0.1w^3.
\]
By (3.3),
\[
q(1)=-q(-1)=\frac{\rho'}{\rho^3}>0.
\tag{3.6}
\]
Here $p$ is the odd part of $f(\rho w)/\rho^3$. To estimate the effect of the shift $m$ and the even terms, let $\|\cdot\|_1$ denote the sum of the absolute values of the coefficients. By the binomial theorem, (3.4), $|m'|<\epsilon$ and $\rho>1$, we get
\[
\begin{aligned}
\|q-p\|_1
&\leq \rho^{-3}\left(5.5|m|(\rho+|m|)^4
 +0.3|m|(\rho+|m|)^2
 +b(\rho+|m|)^2+b+|m'|\right)\\
&\leq 5.5\epsilon(1+\epsilon)^4
 +(0.3\epsilon+b)(1+\epsilon)^2+b+\epsilon
 <0.004.
\end{aligned}
\tag{3.7}
\]
On $|w|=1$, we have
\[
|p(w)|=|1.1\rho^2w^2-0.1|\geq1.1\rho^2-0.1>1,
\]
so (3.7) implies $|q-p|<|p|$. All zeros of $p(w)=w^3(1.1\rho^2w^2-0.1)$ lie in the unit disk. Rouch\'e's theorem therefore shows that all zeros of $q$ lie there as well.

We next show that $|q|$ attains its minimum on the unit circle at $w=\pm1$. Write
\[
|q(e^{it})|^2-|p(e^{it})|^2=C_0+2\sum_{j=1}^5C_j\cos(jt).
\]
Put $e=q-p$. On the unit circle the difference on the left is $p\overline e+\overline p e+|e|^2$. The sum of the absolute values of its Fourier coefficients is at most $2\|p\|_1\|e\|_1+\|e\|_1^2$, by the triangle inequality for products of Laurent polynomials. Since the coefficients at $j$ and $-j$ are equal and $\|p\|_1\leq1.2\rho^2$, (3.7) gives
\[
\sum_{j=1}^5|C_j|
\leq \|p\|_1\|q-p\|_1+\frac12\|q-p\|_1^2
<0.005\rho^2.
\tag{3.8}
\]
By (3.6), $|q(1)|=|q(-1)|$. Thus the cosine expansion above has the same value at $t=0$ and $t=\pi$, which implies $C_1+C_3+C_5=0$. After subtracting the value at $t=0$, this identity lets us pair the odd-indexed cosine terms with $\cos t$. For even $j$,
\[
2|\cos(jt)-1|\leq j^2\sin^2t,
\]
and for odd $j$,
\[
2|\cos(jt)-\cos t|
=4\left|\sin\frac{(j+1)t}{2}\sin\frac{(j-1)t}{2}\right|
\leq(j^2-1)\sin^2t.
\]
Thus, writing $E(t)=|q(e^{it})|^2-|p(e^{it})|^2$, we obtain from (3.8) that
\[
 |E(t)-E(0)|\leq 25\sin^2t\sum_{j=1}^5|C_j|
 \leq 0.125\rho^2\sin^2t.
\]
A direct calculation for $p$ gives
\[
|p(e^{it})|^2-|p(1)|^2=0.44\rho^2\sin^2t.
\]
Combining these estimates yields
\[
|q(e^{it})|^2-|q(1)|^2
\geq(0.44-25\cdot0.005)\rho^2\sin^2t\geq0.
\tag{3.9}
\]

Since all five zeros of $q$ lie in $|w|<1$, the function $w^5/q(w)$ is holomorphic for $|w|>1$ and has a removable singularity at infinity. By (3.9), its modulus on $|w|=1$ is at most $1/q(1)$. The maximum modulus principle on the exterior disk, including infinity, therefore gives
\[
 |q(w)|\geq q(1)|w|^5\qquad (|w|>1).
\]
Substituting $w=(\zeta-m)/\rho$ and using (3.6), we obtain
\[
 L_{R^5}(f(\zeta))=\frac{|f(\zeta)-m'|}{\rho'}
 =\frac{|q(w)|}{q(1)}\geq |w|^5=L_R(\zeta)^5.
\]
This proves (3.5).

Now take any $\zeta=\Psi(Re^{it})/s$ on the scaled curve. If $L_R(\zeta)>1$, then (3.5) applies at every subsequent iterate. Writing $R_j=R^{5^j}$, we obtain
\[
 L_{R_j}(f^j(\zeta))\geq L_R(\zeta)^{5^j}\longrightarrow\infty.
\tag{3.10}
\]
On the other hand, the functional equation gives $s f^j(\zeta)=\Psi(R_j e^{i5^jt})$. Since $\Psi(Te^{i\theta})=Te^{i\theta}+O(T^{-1})$ uniformly in $\theta$, we have
\[
 L_{R_j}(f^j(\zeta))
 =\frac{|\Psi(R_j e^{i5^jt})-h_{R_j}|}{r_{R_j}}
 \longrightarrow 1,
\]
where we used $h_T=O(T^{-2})$ and $r_T=T+O(T^{-1})$. This contradicts (3.10). Thus $L_R(\zeta)\leq1$ for every point of the scaled curve. Returning to the original coordinate, we obtain
\[
 \Gamma_P(R)\subset\overline D(h_R,r_R).
\]
The endpoints $\Psi(-R)$ and $\Psi(R)$ of a diameter of this disk both lie on $\Gamma_P(R)$. Lemma~\ref{lem:diameter} and (3.4) now give
\[
 c(\Gamma_P(R))=h_R=sm(R)<0\qquad (R>1).
\]
The asserted asymptotic formula follows from (3.1).
\end{proof}

\begin{corollary}[Counterexample]\label{cor:counter}
Let $P$ be given by~\eqref{eq:quintic}. For every $k\geq1$ and every $r>1$,
\[
 T_{5^k,J_P}(z)=P^k(z)=F_{5^k}(z)\ne T_{5^k,\Gamma_P(r)}(z).
\]
Thus $J_P$ provides a counterexample to the Mi\~na-D\'{\i}az--Rubin problem.
\end{corollary}
\begin{proof}
By Lemma~\ref{lem:disk}, the geometric center of $J_P$ is the origin. Since $r^{5^k}>1$, Theorem~\ref{thm:counter} gives $c(\Gamma_P(r^{5^k}))<0$. Therefore Theorems~\ref{thm:XQ} and~\ref{thm:BF} give
\[
 T_{5^k,J_P}=P^k=F_{5^k},\qquad
 T_{5^k,\Gamma_P(r)}=P^k-c(\Gamma_P(r^{5^k}))\ne P^k.
\]
\end{proof}

\subsection*{Acknowledgments}
\begingroup\raggedright
The authors thank the anonymous referees for their helpful comments and suggestions. The research is supported in part by National Natural Science Foundation of China (Grant No.~12471073).
\subsection*{AI Use Disclosure:}
The research questions, mathematical insights, and principal constructions originated with the authors.
Generative AI was used to assist with concrete technical problems, calculations, consistency checks, and the
drafting and polishing of the exposition. The authors reviewed the AI-assisted material and take responsibility
for the content of this paper.
\par\endgroup

\end{document}